\documentclass[11pt,a4paper]{article}
\usepackage{amsmath,amssymb,amsthm}
\usepackage[margin=25mm]{geometry}
\usepackage{booktabs}
\PassOptionsToPackage{hyphens}{url}
\usepackage[linktocpage=true]{hyperref}
\usepackage[capitalize]{cleveref}   
\hypersetup{pdftitle={Class number one for some layers of cyclotomic Z\_p-extensions of Q}, pdfauthor={Jun Ueki}}
\usepackage[pagewise, mathlines]{lineno} 
\usepackage{time}

\theoremstyle{plain}
\newtheorem{theorem}{Theorem}[section]
\newtheorem{proposition}[theorem]{Proposition}
\newtheorem{lemma}[theorem]{Lemma}
\newtheorem{corollary}[theorem]{Corollary}
\theoremstyle{definition}
\newtheorem{definition}[theorem]{Definition}
\newtheorem{remark}[theorem]{Remark}

\numberwithin{equation}{section}

\title{\bfseries Class number one for some layers of\\ cyclotomic $\mathbb{Z}_p$-extensions of $\mathbb{Q}$} 
\author{\Large Jun Ueki}
\date{}

\begin{document}
\maketitle
\begin{abstract}
The Weber--Coates class number problem asks whether, for every prime number $p$ and every $n \in \mathbb{Z}_{>0}$, the $n$-th layer of the cyclotomic $\mathbb{Z}_p$-extension of $\mathbb{Q}$ has class number $1$.
We prove without GRH that this holds if $n = 1$ and $29 \le p \le 59$, or if $(p, n)$ is one of $(7, 2)$, $(3, 4)$, $(5, 3)$.
In each case, we first show that many prime ideals are principal; we then bound the class number by an analytic inequality and exclude the prime numbers below this bound.
\end{abstract}

{\renewcommand{\thefootnote}{}\footnotetext{
\textit{Programs and certificates.} \url{https://github.com/uekijun46/class-number-one}}}

{\small \setcounter{tocdepth}{2}\tableofcontents}

\section{Introduction} \label{sec:intro}

\subsection{Main result and outline of the proof} \label{sec:results}

For each positive integer $m$, let $k_m$ denote the unique subfield of degree $m$ of the cyclotomic $\hat{\mathbb{Z}}$-extension of $\mathbb{Q}$, and let $h(k_m)$ denote its class number.
In this note, we consider only the fields $k_{p^n}$, where $p$ is a prime number and $n$ is a positive integer.
The field $k_{p^n}$ is the $n$-th layer of the cyclotomic $\mathbb{Z}_p$-extension of $\mathbb{Q}$.
This field is denoted by $\mathbb{B}_{p,n}$ in \cite{Miller2015JNT}.

Since the dawn of algebraic number theory in the early 19th century, the quest for number fields with trivial class numbers has been of great interest.
In 1886, Weber \cite{HWeber1886} proved that $h(k_{2^n})$ is odd for every $n$.
Whether $h(k_{2^n}) = 1$ holds for every $n$ is known as Weber's class number problem.
Coates \cite{Coates2012ICCM} asked whether $h(k_{p^n}) = 1$ holds for every prime number $p$ and every positive integer $n$; we call this question the Weber--Coates class number problem.
Before this note, the equality $h(k_{p^n}) = 1$ was proved without the generalized Riemann hypothesis (GRH) for every prime power $p^n \le 19$ and for $p^n \in \{5^2, 3^3, 2^5, 2^6, 2^7\}$; recently, Chakkour and Kim \cite{ChakkourKim2026-B23} proved it for $p^n = 23$, with the certificate in \cite{Chakkour2026b23}.
Under GRH, it was also proved for $p^n \in \{29, 31, 3^4\}$ (\cref{sec:earlier}).
In this note, we prove the following theorem without assuming GRH.

\begin{theorem} \label{thm:main}
Let $p^n \in \{29,\ 31,\ 37,\ 41,\ 43,\ 47,\ 7^2,\ 53,\ 59,\ 3^4,\ 5^3\}$.
Then the class number of $k_{p^n}$ is $1$.
\end{theorem}

Together with the earlier results, \cref{thm:main} shows that $h(k_p) = 1$ for every prime number $p \le 59$.
Our method also applies to $p^n = 23$; it gives a second proof of the theorem of Chakkour and Kim (\cref{rem:23}).

The ingredients of the proofs are known.
A \emph{split prime} of $k_{p^n}$ is a prime number that splits completely in $k_{p^n}$, and a prime number is \emph{settled} if every prime ideal of $k_{p^n}$ above it is principal.
Each proof has three steps.
\begin{enumerate}
\item \emph{Principal prime ideals.}
We show that the prime ideals above many split primes are principal.
We do not compute generators.
We use elements $\alpha = c + \sum_i a_i \eta_i$ of the ring of integers, where the $\eta_i$ are Gaussian periods and $c$ and the $a_i$ are small integers, and we factor their norms.
The factorization of the ideal generated by $\alpha$ gives an equation between the classes of prime ideals.
This is the principle of the algorithms that compute class groups from relations \cite{HafnerMcCurley1989JAMS, Buchmann1990}.
For $p^n \in \{23, 29, 7^2, 3^4\}$, each split prime is settled by a single relation (\cref{sec:one}); Chakkour and Kim \cite{ChakkourKim2026-B23} used relations in this way for $p^n = 23$.
For the other eight fields, the factorizations are regarded as vectors over the ring $\mathbb{Z}[e^{2\pi i/p^n}]$, and exact linear algebra over this ring shows that the classes are trivial (\cref{sec:joint}).
By a theorem of Iwasawa, it suffices that these vectors generate a submodule whose index is a power of $p$.
\item \emph{An upper bound.}
If the prime ideals of step 1 are principal, then an analytic inequality gives an upper bound for $h(k_{p^n})$.
For $p^n \in \{23, 29, 7^2, 3^4\}$, we use Miller's inequality \cite{Miller2014ActaArith}.
For the other eight fields, we use the method of Grantham and Smith \cite{GranthamSmith2026-arXiv}.
An identity of Friedman \cite{Friedman1989Invent} expresses the regulator as a sum over the principal ideals, and the products of the principal prime ideals of step 1 give a lower bound for the regulator.
For $p^n \in \{53, 59, 5^3\}$, we use a more general identity of the same paper \cite[Theorem 2.1]{Friedman1989Invent}, which depends on a polynomial $\psi$ (\cref{prop:family}).
For $p^n = 53$, a floating-point computation indicates that the first identity, which is the case $\psi = 1$, gives no bound with our prime ideals (\cref{rem:psi}).
\item \emph{Excluding prime numbers.}
Let $\ell$ be a prime number that divides $h(k_{p^n})$.
Then $\ell \ne p$ by a theorem of Iwasawa; let $f$ denote the order of $\ell$ modulo $p^n$.
By a result of Masley and van der Linden, the number $\ell^f$ divides $h(k_{p^n})$.
For $p^n \in \{23, 29, 7^2, 3^4\}$, the bound of step 2 is smaller than every such number $\ell^f$.
For the other eight fields, each prime number $\ell$ with $\ell^f$ below the bound is excluded by a criterion involving cyclotomic units (\cref{lem:units}).
\end{enumerate}
\Cref{tab:summary} shows the three steps for each field.

For $p^n \in \{23, 29, 7^2, 3^4\}$, Miller's inequality requires that all split primes up to a large bound are settled, and they are settled one by one.
For the other eight fields, the norms of the elements with small coefficients are too large for this; for $p^n = 31$, for example, Miller's inequality would require split primes up to about $10^{11}$ or more.
Friedman's identity needs far fewer prime ideals, but its bound is large, so that step 3 requires a computation.
For $p^n \in \{53, 59, 5^3\}$, step 1 is the main part of the work: it uses about $7 \cdot 10^4$ to $4 \cdot 10^5$ elements, chosen among more than $10^6$ elements that were found by a search.

In each proof, a computer verifies finitely many statements.
We call the lists of the elements of step 1 the \emph{certificates}, and we call the programs that verify them the \emph{verifiers}.
For each field, a verifier proves from a certificate that the prime numbers of a finite set are settled (\cref{prop:one,prop:joint}).
A second program proves the inequality for $h(k_{p^n})$ (\cref{prop:boundmiller,prop:boundfriedman}).
For the eight fields of \cref{tab:joint}, further programs apply the criterion of step 3 to each of finitely many prime numbers $\ell$ (\cref{prop:ell}).
All these statements are proved with exact integer arithmetic, with exact arithmetic modulo prime numbers, or with the ball arithmetic of Arb \cite{Johansson2017IEEE, Johansson2018ICMS}, which is part of FLINT \cite{FLINT}.
Floating-point numbers were used only in the searches, in the choice of parameters, and in products of integers that are exact in floating-point arithmetic (\cref{rem:det}).
The certificates are too large to be printed.
They are available, together with the programs, in the repository \cite{Ueki-class-number-one-repo}.
\Cref{rem:data} gives the checksums of the certificates for $p^n \in \{53, 59, 5^3\}$.

\begin{table}[!ht]
\centering
\footnotesize
\setlength{\tabcolsep}{4pt}
\begin{tabular}{clllr}
\toprule
$p^n$ & settled split primes (step 1) & step 2 & $h(k_{p^n}) <$ & $\ell$ tested \\
\midrule
$23$ & all $q < 5 \cdot 10^7$ ($130\,425$) & Miller & $30.1354$ & none \\
$29$ & all $q < 4 \cdot 10^9$ ($6\,549\,261$) & Miller & $42.7877$ & none \\
$7^2$ & all $q \le 2.2 \cdot 10^7$ ($28\,381$) & Miller & $152.0639$ & none \\
$3^4$ & all $q < 3 \cdot 10^{10}$ ($16\,049\,777$) & Miller & $99.8767$ & none \\
\midrule
$31$ & all $q < 10^6$ ($2498$) & $\psi = 1$ & $444.9206$ & $3$ \\
$37$ & $3832$ primes, all $q < 347\,609$ & $\psi = 1$ & $10\,656.72$ & $38$ \\
$41$ & $4434$ primes, all $q < 597\,133$ & $\psi = 1$ & $65\,647.61$ & $167$ \\
$43$ & $3528$ primes, all $q < 359\,129$ & $\psi = 1$ & $66\,467.43$ & $166$ \\
$47$ & $9154$ primes, all $q < 1\,000\,793$ & $\psi = 1$ & $144\,939.68$ & $294$ \\
$53$ & $126\,761$ primes, all $q < 10^6$ & $\psi \ne 1$ & $7.7426 \cdot 10^9$ & $79\,193\,043$ \\
$59$ & $58\,566$ primes, all $q < 10^6$ & $\psi \ne 1$ & $7.6823020 \cdot 10^{10}$ & $58\,012\,787$ \\
$5^3$ & $251\,373$ primes, all $q < 31\,620\,443$ & $\psi \ne 1$ & $9.5691 \cdot 10^9$ & $4\,550\,043$ \\
\bottomrule
\end{tabular}
\caption{The three steps for each field. In the second column, $q$ runs over the split primes of $k_{p^n}$, and a split prime is settled if the prime ideals above it are principal. The third column shows the inequality of step 2: Miller's inequality, or Friedman's identity with the polynomial $\psi$ of \cref{prop:family}. The last column counts the odd prime numbers $\ell$ to which \cref{lem:units} was applied; see \cref{tab:ell}. The row $p^n = 23$ gives a second proof of the result of Chakkour and Kim \cite{ChakkourKim2026-B23}.}
\label{tab:summary}
\end{table}

\subsection{Earlier results and related work} \label{sec:earlier}
Before this note, the following cases of the equality $h(k_{p^n}) = 1$ were proved without GRH (cf.\ \cite[Table 1]{Miller2015JNT}).
The cases $p^n \in \{2, 3, 2^2\}$ follow from the Minkowski bound (for $p^n \in \{2, 2^2\}$, see also \cite[Section 1]{GranthamSmith2026-arXiv}).
Cohn \cite{Cohn1960NumerMath} proved the case $p^n = 2^3$, Bauer \cite{Bauer1969JNT} the cases $p^n \in \{2^4, 3^2, 5, 7\}$, Masley \cite{Masley1978Compositio} the case $p^n = 3^3$, and van der Linden \cite{vanderLinden1982MathComp} the case $p^n = 2^5$.
Miller proved the cases $p^n = 2^6$ \cite{Miller2014ActaArith}, $p^n \in \{5^2, 11\}$ \cite{Miller2014JCM}, and $p^n \in \{13, 17, 19\}$ \cite[Theorem 7]{Miller2015JNT}.
Grantham and Smith proved the case $p^n = 2^7$ \cite[Theorem 1.1]{GranthamSmith2026-arXiv}.
Chakkour and Kim proved the case $p^n = 23$ \cite{ChakkourKim2026-B23}, with the certificate in \cite{Chakkour2026b23}.

Under GRH, the equality was proved for $p^n = 3^4$ by van der Linden \cite[Theorem 2]{vanderLinden1982MathComp}, for $p^n = 23$ by Coates, Liang, and Mih\u{a}ilescu (see \cite{Coates2012ICCM}), for $p^n \in \{29, 31\}$ by Miller \cite[Table 2]{Miller2015JNT}, and for $p^n = 2^7$ by Miller \cite{Miller2014ActaArith}.
The cases $p^n = 23$ and $p^n = 2^7$ were later proved without GRH, as stated above.
To our knowledge, for $p^n \in \{37, 41, 43, 47, 7^2, 53, 59, 5^3\}$, the class number of $k_{p^n}$ was not known before, even under GRH.

The proof of Chakkour and Kim for $p^n = 23$ uses Miller's inequality and relations of the same kind as in \cref{sec:one}, for elements $c + \sum_i a_i \eta_i$ whose coefficients all lie in $\{-1, 0, 1\}$.
For $p^n \in \{23, 29, 7^2, 3^4\}$, steps 1 and 2 of this note use the same method; we find the elements mainly by lattice reduction, and not by an exhaustive search.
For $p^n = 23$, our computation gives a second proof of their result, with relations that we computed with our own programs (\cref{rem:23}).

The field $k_{2^7}$ of Grantham and Smith is the maximal real subfield of $\mathbb{Q}(e^{2\pi i/512})$.
They also announce a manuscript in preparation \cite[Section 4]{GranthamSmith2026-arXiv}.
According to this announcement, they have checked or determined the class number of every maximal real subfield of degree less than $128$ of a cyclotomic field, and of some such subfields of degree less than $512$.
Among the fields of \cref{thm:main}, only $k_{3^4} = \mathbb{Q}(e^{2\pi i/243})^+$ is the maximal real subfield of a cyclotomic field; its degree is $81$, so that the announcement covers it.

Gras \cite{Gras2021JNT} studied the fields $k_m$ for all positive integers $m$.
Let $\ell$ be an odd prime number with $\ell \nmid m$, and let $\mathcal{T}_\ell(k_m)$ denote the torsion subgroup of the Galois group of the maximal abelian pro-$\ell$ extension of $k_m$ that is unramified outside $\ell$.
The group $\mathcal{T}_\ell(k_m)$ is finite.
Its order is the product of the order of the $\ell$-part of the class group of $k_m$ and the order of a finite group that Gras calls the normalized $\ell$-adic regulator of $k_m$ \cite[(1) and Lemma 2.1]{Gras2021JNT}.
If $\ell$ splits completely in $k_m$, then $\ell$ divides $h(k_{m\ell})$ if and only if $\mathcal{T}_\ell(k_m)$ is not trivial \cite[Theorem 7.5]{Gras2021JNT}.
For example, $487$ divides $h(k_{3^4 \cdot 487})$; see \cite[Corollary 7.6]{Gras2021JNT} and the references given there.
Gras decomposed $\mathcal{T}_\ell(k_m)$ into components and gave a criterion for the nontriviality of each component in terms of $\ell$-adic $L$-functions \cite[Section 2.4 and Theorem 4.6]{Gras2021JNT}.
This criterion does not distinguish the contribution of the class group from the contribution of the regulator.
The table in \cite[Section 4.1]{Gras2021JNT} shows that $\mathcal{T}_\ell(k_{p^n})$ is not trivial for the following eight pairs $(p^n, \ell)$: $(29, 59)$, $(37, 4441)$, $(43, 173)$, $(47, 283)$, $(3^4, 487)$, $(3^4, 1621)$, $(5^3, 2251)$, and $(5^3, 27751)$.
By \cref{thm:main}, for each field $k_{p^n}$ of the theorem and for every odd prime number $\ell \ne p$, the order of $\mathcal{T}_\ell(k_{p^n})$ is equal to the order of the normalized $\ell$-adic regulator of $k_{p^n}$.
In particular, for these eight pairs, the normalized $\ell$-adic regulator of $k_{p^n}$ is not trivial.

Proofs of the Riemann hypothesis for the Dedekind zeta functions of totally real fields were recently reported \cite{AxiomMath2026ERH-Hexagon, Liu2026ERH-arXiv}.
This note contains no result that assumes GRH.

\section{The fields \texorpdfstring{$k_{p^n}$}{k(p^n)} and Gaussian periods} \label{sec:field}

Let $p^n$ be $23$ or one of the eleven degrees in \cref{thm:main}; the prime number $p$ is odd.
For a nonzero integer $m$, let $\zeta_m = e^{2\pi i/m} \in \mathbb{C}$.
We identify the cyclic group $(\mathbb{Z}/p^{n+1}\mathbb{Z})^\times$ of order $(p-1)p^n$ with the Galois group of $\mathbb{Q}(\zeta_{p^{n+1}})/\mathbb{Q}$: the class of an integer $a$ prime to $p$ corresponds to the automorphism $\zeta_{p^{n+1}} \mapsto \zeta_{p^{n+1}}^a$.
Let $H$ denote the subgroup of order $p - 1$ of $(\mathbb{Z}/p^{n+1}\mathbb{Z})^\times$.
The subfield of $\mathbb{Q}(\zeta_{p^{n+1}})$ fixed by $H$ is the unique subfield of degree $p^n$; hence it is the field $k_{p^n}$.
It is totally real, since $H$ contains the class of $-1$, and its subfields are the fields $k_{p^j}$ with $0 \le j \le n$, where $k_1 = \mathbb{Q}$.
The Galois group $\operatorname{Gal}(k_{p^n}/\mathbb{Q})$ is cyclic of order $p^n$.
Let $O_{k_{p^n}}$ denote the ring of integers of $k_{p^n}$.

Let $g$ be a generator of $(\mathbb{Z}/p^{n+1}\mathbb{Z})^\times$.
Since $g^{p^n} \in H$, the Gaussian period
\[
\eta_i = \sum_{a \in H} \zeta_{p^{n+1}}^{g^i a} \in O_{k_{p^n}}
\]
is defined for $i \in \mathbb{Z}/p^n\mathbb{Z}$.
Let $\sigma$ denote the restriction to $k_{p^n}$ of the automorphism $\zeta_{p^{n+1}} \mapsto \zeta_{p^{n+1}}^g$ of $\mathbb{Q}(\zeta_{p^{n+1}})$.
Then $\sigma$ generates $\operatorname{Gal}(k_{p^n}/\mathbb{Q})$, and $\sigma(\eta_i) = \eta_{i+1}$ for every $i \in \mathbb{Z}/p^n\mathbb{Z}$.
The certificates use $g = 5$ for $p^n \in \{23, 47\}$, $g = 6$ for $p^n = 41$, $g = 3$ for $p^n \in \{31, 43, 7^2\}$, and $g = 2$ for the other fields.

\begin{lemma} \label{lem:field}
\begin{enumerate}
\item The discriminant of $k_{p^n}$ is $D = p^e$ with $e = \sum_{j=1}^{n} (j+1)(p-1)p^{j-1}$.
\item Let $q \ne p$ be a prime number.
The residue degree of $q$ in $k_{p^n}$ is the order of the class of $q$ in $(\mathbb{Z}/p^{n+1}\mathbb{Z})^\times/H$.
In particular, $q$ splits completely in $k_{p^n}$ if and only if $q^{p-1} \equiv 1 \pmod{p^{n+1}}$.
\item The prime number $p$ is totally ramified in $k_{p^n}$.
The prime ideal $\mathfrak{p}$ of $k_{p^n}$ above $p$ is generated by $\pi = \prod_{a \in H} (1 - \zeta_{p^{n+1}}^a)$, and $N_{k_{p^n}/\mathbb{Q}}(\pi) = p$.
\item The only roots of unity in $k_{p^n}$ are $\pm 1$, and the different of $k_{p^n}$ is a power of $\mathfrak{p}$, so that it is principal.
\item Let $c$ and $a_i$ ($i \in \mathbb{Z}/p^n\mathbb{Z}$) be integers, and put $\alpha = c + \sum_i a_i \eta_i$.
Then $N_{k_{p^n}/\mathbb{Q}}(\alpha) = \prod_{j \in \mathbb{Z}/p^n\mathbb{Z}} ( c + \sum_{i} a_i \eta_{i+j} )$, and $|N_{k_{p^n}/\mathbb{Q}}(\alpha)| \le ( |c| + (p-1) \sum_i |a_i| )^{p^n}$.
\end{enumerate}
\end{lemma}

\begin{proof}
These are standard facts about subfields of cyclotomic fields; see \cite[Chapters 2 and 3]{Washington}.
For (1), the group of Dirichlet characters associated with $k_{p^n}$ contains exactly $(p-1)p^{j-1}$ characters of conductor $p^{j+1}$ for $1 \le j \le n$, and the assertion follows from the conductor-discriminant formula.
For (3), the element $\pi$ is the norm of $1 - \zeta_{p^{n+1}}$ from $\mathbb{Q}(\zeta_{p^{n+1}})$ to $k_{p^n}$.
\end{proof}

By \cref{lem:field}(2), the split primes of $k_{p^n}$ are the prime numbers $q \ne p$ with $q^{p-1} \equiv 1 \pmod{p^{n+1}}$.
Recall that a prime number $q$ is settled if every prime ideal of $k_{p^n}$ above $q$ is principal.
Let $R(k_{p^n})$ denote the regulator of $k_{p^n}$.
The analytic class number formula reads
\begin{equation} \label{eq:cnf}
h(k_{p^n}) R(k_{p^n}) = \frac{\sqrt{D}}{2^{p^n-1}} \prod_\chi L(1, \chi) ,
\end{equation}
where $\chi$ runs over the $p^n - 1$ nontrivial characters of $\operatorname{Gal}(k_{p^n}/\mathbb{Q})$, regarded as primitive Dirichlet characters.

\section{Preliminaries} \label{sec:known}

This section collects the known facts that the three steps use: a theorem of Iwasawa, a result of Masley and van der Linden, and the class numbers of the proper subfields of the twelve fields of \cref{tab:summary}.

\begin{proposition}[Iwasawa] \label{prop:iwasawa}
The prime number $p$ does not divide $h(k_{p^n})$.
\end{proposition}

\begin{proof}
The extension $k_{p^n}/\mathbb{Q}$ is cyclic of degree $p^n$, and $p$ is the only prime number that ramifies in it.
Hence the assertion follows from a theorem of Iwasawa \cite{Iwasawa1956c}; see \cite[Theorem 10.4]{Washington}.
\end{proof}

The following is Masley's rank corollary \cite[Corollary 2.15]{Masley1978Compositio}; see also \cite[Theorems 6 and 8]{vanderLinden1982MathComp}.
We include a short proof.

\begin{proposition}[Masley, van der Linden] \label{prop:masley}
Let $L/F$ be a cyclic extension of number fields of degree $d$, and let $\ell$ be a prime number that does not divide $d$.
Suppose that $\ell$ does not divide the class number of any field $L'$ with $F \subseteq L' \subsetneq L$.
Let $f$ denote the order of $\ell$ in $(\mathbb{Z}/d\mathbb{Z})^\times$.
If $\ell$ divides the class number of $L$, then $\ell^f$ divides the class number of $L$.
\end{proposition}

\begin{proof}
Let $W$ denote the $\ell$-part of the class group of $L$, and let $\delta$ be a generator of $\operatorname{Gal}(L/F)$.
The ring $\mathbb{Z}_\ell[\operatorname{Gal}(L/F)]$ is the product of the rings $\mathbb{Z}_\ell[x]/(\Phi_{d'}(x))$, where $d'$ runs over the positive divisors of $d$.
For $d' < d$, the corresponding component of $W$ is trivial.
Indeed, the norm element of the subgroup generated by $\delta^{d'}$ acts on $W$ as zero, since it factors through the class group of the fixed field of $\delta^{d'}$.
On this component, it acts as multiplication by $d/d'$, which is a unit of $\mathbb{Z}_\ell$.
Hence $W$ is a module over $\mathbb{Z}_\ell[x]/(\Phi_d(x))$, which is a product of copies of the ring of integers of the unramified extension of $\mathbb{Q}_\ell$ of degree $f$.
The order of every finite module over this ring is a power of $\ell^f$.
\end{proof}

\begin{proposition} \label{prop:sub}
The fields $k_3$, $k_{3^2}$, $k_{3^3}$, $k_5$, $k_{5^2}$, and $k_7$ have class number $1$.
\end{proposition}

\begin{proof}
By a theorem of van der Linden \cite[Theorem 1]{vanderLinden1982MathComp}, a real abelian field has class number $1$ if its conductor is a prime power $q$ with $\varphi(q) \le 66$.
The conductors of $k_3$, $k_{3^2}$, $k_{3^3}$, $k_5$, and $k_7$ are $9$, $27$, $81$, $25$, and $49$.

Miller proved that $\mathbb{Q}(\zeta_{125})^+$ has class number $1$ \cite[Theorem 1.1]{Miller2014JCM}.
This field contains $k_{5^2}$, and the extension $\mathbb{Q}(\zeta_{125})^+/k_{5^2}$ has degree $2$ and is ramified at the prime ideal above $5$.
Hence the norm map between the class groups is surjective, so that $h(k_{5^2}) = 1$.
\end{proof}

Every proper subfield of each of the twelve fields of \cref{tab:summary} is $\mathbb{Q}$ or one of the fields of \cref{prop:sub}; hence it has class number $1$.

\begin{corollary} \label{cor:rank}
Let $\ell$ be a prime number that divides $h(k_{p^n})$.
Then $\ell \ne p$, and $\ell^f$ divides $h(k_{p^n})$, where $f$ denotes the order of $\ell$ in $(\mathbb{Z}/p^n\mathbb{Z})^\times$.
\end{corollary}

\begin{proof}
This follows from \cref{prop:iwasawa} and from \cref{prop:masley} for $L = k_{p^n}$ and $F = \mathbb{Q}$.
\end{proof}

\begin{lemma} \label{lem:nonsplit}
Let $r \ne p$ be a prime number that is not a split prime of $k_{p^n}$.
Then $r$ is settled.
\end{lemma}

\begin{proof}
The decomposition field of $r$ in $k_{p^n}$ is a proper subfield of $k_{p^n}$, so that it has class number $1$.
Every prime ideal of this field above $r$ is inert in $k_{p^n}$.
Hence every prime ideal of $k_{p^n}$ above $r$ is generated by a principal ideal of the decomposition field.
\end{proof}

\section{Principal prime ideals} \label{sec:principal}

This section carries out step 1.
\Cref{sec:one} treats the four fields $k_{p^n}$ with $p^n \in \{23, 29, 7^2, 3^4\}$ (\cref{prop:one}), and \cref{sec:joint} treats the other eight fields (\cref{prop:joint}).

\subsection{Settling split primes one by one} \label{sec:one}

In this subsection, each split prime $q$ is settled by a single element: its norm is divisible by $q$ exactly once, and the other split primes that divide the norm are already settled.

\begin{definition} \label{def:relation}
Let $q$ be a split prime of $k_{p^n}$.
A \emph{relation for $q$} is an element $\alpha \in O_{k_{p^n}}$ such that $q$ divides the integer $N_{k_{p^n}/\mathbb{Q}}(\alpha)$ and $q^2$ does not divide it.
\end{definition}

For example, let $p^n = 23$ and $\alpha = -\eta_1 + \eta_{16} - \eta_{17} - \eta_{19} + \eta_{20}$.
Then $N_{k_{p^n}/\mathbb{Q}}(\alpha) = 7669 \cdot 246\,319 \cdot 1\,047\,779$, and these three prime numbers are split primes of $k_{p^n}$.
Hence $\alpha$ is a relation for each of them.
Our certificate uses it as the relation $\alpha_q$ of \cref{prop:range} for $q = 1\,047\,779$, since the other two split primes are smaller than $q$.

\begin{lemma} \label{lem:relation}
Let $q$ be a split prime of $k_{p^n}$, and let $\alpha$ be a relation for $q$.
If every split prime $r \ne q$ that divides $N_{k_{p^n}/\mathbb{Q}}(\alpha)$ is settled, then $q$ is settled.
\end{lemma}

\begin{proof}
Every prime ideal of $k_{p^n}$ above $q$ has norm $q$.
Hence exactly one prime ideal $\mathfrak{q}$ above $q$ contains $\alpha$, and $\alpha O_{k_{p^n}} = \mathfrak{q}\mathfrak{a}$, where $\mathfrak{a}$ is a product of prime ideals above prime numbers $r \ne q$ dividing $N_{k_{p^n}/\mathbb{Q}}(\alpha)$.
Each such $r$ is settled: by \cref{lem:field} if $r = p$, by \cref{lem:nonsplit} if $r$ is not a split prime, and by assumption otherwise.
Hence $\mathfrak{q}$ is principal, and so are its conjugates.
\end{proof}

\begin{proposition} \label{prop:range}
Let $Q_0 < Q_1$ be positive real numbers.
Suppose that every split prime $q < Q_0$ is settled.
Suppose further that, for every split prime $q$ with $Q_0 \le q < Q_1$, there is a relation $\alpha_q$ for $q$ such that every split prime $r \ne q$ that divides $N_{k_{p^n}/\mathbb{Q}}(\alpha_q)$ satisfies $r < q$.
Then every split prime $q < Q_1$ is settled.
\end{proposition}

\begin{proof}
Suppose that the assertion is false, and let $q$ denote the least split prime below $Q_1$ that is not settled.
Then $q \ge Q_0$, and every split prime $r \ne q$ that divides $N_{k_{p^n}/\mathbb{Q}}(\alpha_q)$ is settled by the choice of $q$.
This contradicts \cref{lem:relation}.
\end{proof}

In \cref{prop:range}, the condition on $q$ does not refer to the other relations.
Hence it can be verified separately for disjoint intervals of split primes.
More generally, let $\alpha_1, \dots, \alpha_t$ be relations for split primes $q_1, \dots, q_t$.
Suppose that, for every $i$, each split prime $r \ne q_i$ dividing $N_{k_{p^n}/\mathbb{Q}}(\alpha_i)$ is one of $q_1, \dots, q_{i-1}$ or is already known to be settled.
Then $q_1, \dots, q_t$ are settled.

\begin{proposition} \label{prop:one}
\begin{enumerate}
\item Every split prime $q < 5 \cdot 10^7$ of $k_{23}$ is settled; there are $130\,425$ of them.
\item Every split prime $q < 4 \cdot 10^9$ of $k_{29}$ is settled; there are $6\,549\,261$ of them.
\item There is a set $S_7$ of $29\,835$ settled split primes of $k_{7^2}$ that contains all $28\,381$ split primes $q \le 2.2 \cdot 10^7$.
\item Every split prime $q < 3 \cdot 10^{10}$ of $k_{3^4}$ is settled; there are $16\,049\,777$ of them.
\end{enumerate}
\end{proposition}

\begin{proof}
(1), (2) For the $150$ split primes of $k_{23}$ below $3 \cdot 10^4$, and for the $327$ split primes of $k_{29}$ below $10^5$, the certificates give an element of $O_{k_{p^n}}$ whose norm has absolute value $q$.
For the other split primes, they give relations as in \cref{prop:range}, with $Q_0 = 3 \cdot 10^4$ and $Q_0 = 10^5$, respectively.

(3) The least split prime of $k_{7^2}$ is $19$, and it divides the norms of most elements with small coefficients.
We show that $19$ is settled as follows.
The certificate gives eight elements of $O_{k_{p^n}}$ whose norms have the form $\pm 7^a 19^k$, and for each of them exactly $k$ of the $49$ prime ideals above $19$ contain the element.
Hence each of the $8 \cdot 49$ conjugates of these elements gives a vector in $\{0, 1\}^{49}$ that describes a principal product of prime ideals above $19$.
These vectors generate $\mathbb{Z}^{49}$; this is verified by a Hermite normal form.
The certificate then gives a list of $29\,834$ relations, arranged as described after \cref{prop:range}.

(4) The certificate gives a list of $8699$ relations, arranged in this way, which settles all $8160$ split primes below $10^7$.
For the $16\,041\,617$ split primes $q$ with $10^7 \le q < 3 \cdot 10^{10}$, it gives relations as in \cref{prop:range} with $Q_0 = 10^7$.

In all cases, a program verifies each relation: it computes the norm of the element exactly, it checks the stated factorization, and it proves that the factors are prime numbers.
It also checks the conditions on the split primes that divide the norm, and it checks that every split prime of the stated range has a relation.
\end{proof}

\begin{remark} \label{rem:23}
For $k_{23}$, the repository \cite{Chakkour2026b23} obtains relations for $99\,167$ split primes below $5 \cdot 10^7$ and for $55$ larger split primes, by an exhaustive search over the elements whose coefficients lie in $\{-1, 0, 1\}$.
It then deduces $h(k_{23}) < 37.72$ from Miller's inequality; see also \cite[Section 3.1]{ChakkourKim2026-B23}.
Our relations were computed with our own programs, by lattice reduction for each split prime; we did not use the relations of the repository.
The elements of norm $\pm q$ for the small split primes of $k_{23}$ and $k_{29}$ were computed with PARI/GP \cite{PARI}, whose function \texttt{bnfinit} assumes GRH.
This does not affect the proof, since the proof uses only the elements themselves, and their norms are verified.
\end{remark}

\subsection{Settling split primes by linear algebra} \label{sec:joint}

In this subsection, the factorizations of many elements are used simultaneously.
Each factorization gives a vector with entries in a ring $A$, and the split primes are settled if these vectors generate a submodule whose index is finite and is a power of $p$ (\cref{prop:span}).

Put
\[
A = \mathbb{Z}[x]/(\Phi_{p^n}(x)) , \qquad \Phi_{p^n}(x) = \sum_{i=0}^{p-1} x^{i p^{n-1}} .
\]
The ring $A$ is isomorphic to $\mathbb{Z}[\zeta_{p^n}]$.
For $a \in A$, let $\operatorname{Nm}(a)$ denote the norm of the image of $a$ with respect to $\mathbb{Q}(\zeta_{p^n})/\mathbb{Q}$.
For a finite set $T$, let $A^T$ denote the free $A$-module with basis $(e_q)_{q \in T}$.
Let $\operatorname{Cl}$ denote the class group of $k_{p^n}$, written additively, and let $[\mathfrak{a}]$ denote the class of an ideal $\mathfrak{a}$.

\begin{lemma} \label{lem:module}
There is a unique $A$-module structure on $\operatorname{Cl}$ such that $x \cdot [\mathfrak{a}] = [\sigma^{-1}(\mathfrak{a})]$ for every nonzero ideal $\mathfrak{a}$ of $O_{k_{p^n}}$.
\end{lemma}

\begin{proof}
The group $\operatorname{Cl}$ is a module over $\mathbb{Z}[x]/(x^{p^n} - 1)$, where $x$ acts as $\sigma^{-1}$.
The element $\Phi_{p^n}(\sigma^{-1})$ is the norm element of $\operatorname{Gal}(k_{p^n}/k_{p^{n-1}})$.
It acts on $\operatorname{Cl}$ as zero, since the norm of every ideal of $k_{p^n}$ to $k_{p^{n-1}}$ is principal; recall that $k_{p^{n-1}}$ has class number $1$.
\end{proof}

For each split prime $q$, we fix a prime ideal $\mathfrak{q}_q$ of $k_{p^n}$ above $q$.
The prime ideals above $q$ are the $p^n$ distinct ideals $\sigma^{-j}(\mathfrak{q}_q)$ with $j \in \mathbb{Z}/p^n\mathbb{Z}$.

\begin{definition} \label{def:vector}
Let $T$ be a finite set of split primes.
An element $\alpha \in O_{k_{p^n}}$ is \emph{admissible for $T$} if the following two conditions hold.
\begin{enumerate}
\item Every split prime that divides $N_{k_{p^n}/\mathbb{Q}}(\alpha)$ belongs to $T$.
\item For every split prime $q$ that divides $N_{k_{p^n}/\mathbb{Q}}(\alpha)$, the number of elements of the set
\[
J_q(\alpha) = \{ j \in \mathbb{Z}/p^n\mathbb{Z} \mid \alpha \in \sigma^{-j}(\mathfrak{q}_q) \}
\]
is the exponent of $q$ in $N_{k_{p^n}/\mathbb{Q}}(\alpha)$.
\end{enumerate}
In this case, the \emph{vector of $\alpha$} is the element $v(\alpha) = \sum_{q} ( \sum_{j \in J_q(\alpha)} x^j ) e_q$ of $A^T$, where $q$ runs over the split primes that divide $N_{k_{p^n}/\mathbb{Q}}(\alpha)$.
\end{definition}

Condition (2) means that no prime ideal above a split prime divides $\alpha O_{k_{p^n}}$ more than once.

For example, let $p^n = 31$ and $\alpha = -2 + \eta_0 + \eta_2 + \eta_{17} - \eta_{25}$.
Then $N_{k_{p^n}/\mathbb{Q}}(\alpha) = -q_1 q_2 q_3$ with the split primes $q_1 = 85\,903$, $q_2 = 478\,139$, and $q_3 = 926\,633$.
Hence exactly one prime ideal above each $q_i$ contains $\alpha$, and $\alpha$ is admissible for every set $T$ that contains $q_1$, $q_2$, and $q_3$.
Its vector is $v(\alpha) = x^{j_1} e_{q_1} + x^{j_2} e_{q_2} + x^{j_3} e_{q_3}$, where $J_{q_i}(\alpha) = \{j_i\}$.
The exponents $j_i$ depend on the choice of the ideals $\mathfrak{q}_{q_i}$.
This element belongs to our certificate for $k_{31}$.

\begin{proposition} \label{prop:span}
Let $T$ be a finite set of split primes, and let $\alpha_1, \dots, \alpha_r$ be elements of $O_{k_{p^n}}$ that are admissible for $T$.
Let $\mathcal{L}$ denote the submodule of $A^T$ generated by $v(\alpha_1), \dots, v(\alpha_r)$.
If the index of $\mathcal{L}$ in $A^T$ is finite and is a power of $p$, then every prime number in $T$ is settled.
\end{proposition}

\begin{proof}
Let $\phi \colon A^T \to \operatorname{Cl}$ denote the homomorphism of $A$-modules that sends $e_q$ to $[\mathfrak{q}_q]$.
Let $\alpha \in O_{k_{p^n}}$ be an element that is admissible for $T$.
By condition (2), the ideal $\alpha O_{k_{p^n}}$ is the product of the ideals $\sigma^{-j}(\mathfrak{q}_q)$ with $j \in J_q(\alpha)$, of a power of $\mathfrak{p}$, and of prime ideals above prime numbers that are not split primes.
The last two kinds of ideals are principal by \cref{lem:field,lem:nonsplit}.
Hence $\phi(v(\alpha)) = 0$ by \cref{lem:module}.
Therefore $\phi$ vanishes on $\mathcal{L}$, and the image of $\phi$ is a quotient of $A^T/\mathcal{L}$, whose order is a power of $p$.
By \cref{prop:iwasawa}, the image is trivial.
Hence $\mathfrak{q}_q$ is principal for every $q \in T$, and so are its conjugates.
\end{proof}

We bound the index of $\mathcal{L}$ by the following two lemmas.

\begin{lemma} \label{lem:pivot}
Let $T$ be a finite set, let $V$ be a finite subset of $A^T$, and let $q_0 \in T$ and $v_0 \in V$.
Suppose that the coefficient $u$ of $e_{q_0}$ in $v_0$ is a unit of $A$.
For each $v \in V$ with $v \ne v_0$, let $b_v$ denote the coefficient of $e_{q_0}$ in $v$, and put $v' = v - b_v u^{-1} v_0 \in A^{T \setminus \{q_0\}}$.
Let $\mathcal{L}$ denote the submodule of $A^T$ generated by $V$, and let $\mathcal{L}'$ denote the submodule of $A^{T \setminus \{q_0\}}$ generated by the elements $v'$.
Then the $A$-modules $A^T/\mathcal{L}$ and $A^{T \setminus \{q_0\}}/\mathcal{L}'$ are isomorphic.
\end{lemma}

\begin{proof}
The homomorphism $A^{T \setminus \{q_0\}} \to A^T/\mathcal{L}$ induced by the inclusion is surjective, since $u$ is a unit and $v_0 \in \mathcal{L}$.
The module $\mathcal{L}$ is generated by $v_0$ and the elements $v'$, and an element $b v_0 + \sum_v b'_v v'$ lies in $A^{T \setminus \{q_0\}}$ if and only if $b = 0$.
Hence the kernel is $\mathcal{L}'$.
\end{proof}

\begin{lemma} \label{lem:det}
Let $t$ be a positive integer, let $\mathcal{L}$ be a submodule of $A^t$, and let $C_1, \dots, C_k$ be square matrices of size $t$ with entries in $A$ whose rows belong to $\mathcal{L}$.
Let $d$ denote the greatest common divisor of the integers $\operatorname{Nm}(\det C_1), \dots, \operatorname{Nm}(\det C_k)$.
If $d \ne 0$, then the index of $\mathcal{L}$ in $A^t$ is finite and divides $d$.
\end{lemma}

\begin{proof}
Let $C$ be one of the matrices with $\operatorname{Nm}(\det C) \ne 0$.
The $\mathbb{Z}$-linear map $y \mapsto yC$ from $A^t$ to $A^t$ has determinant $\prod_\iota \det \iota(C) = \operatorname{Nm}(\det C)$, where $\iota$ runs over the embeddings of $\mathbb{Q}(\zeta_{p^n})$ into $\mathbb{C}$.
Hence its image has index $|\operatorname{Nm}(\det C)|$ in $A^t$.
The image is contained in $\mathcal{L}$, so that the index of $\mathcal{L}$ is finite and divides $\operatorname{Nm}(\det C)$.
Since this holds for every such matrix, the index divides $d$.
\end{proof}

The elements $\pm x^j$ of $A$ are units, and \cref{lem:pivot} is applied only with such units $u$.
Vectors may be discarded at any step, since this can only increase the index.

\begin{proposition} \label{prop:joint}
Let $p^n$ be one of the values in \cref{tab:joint}.
Then there exist a finite set $T$ of split primes of $k_{p^n}$ and elements $\alpha_1, \dots, \alpha_r \in O_{k_{p^n}}$ of the form $c + \sum_i a_i \eta_i$ with $a_i \in \{-1, 0, 1\}$ that have the following properties.
\begin{enumerate}
\item The numbers $|T|$ and $r$ are those of the table, and $T$ contains every split prime $q < Y$, with $Y$ as in the table.
\item The elements $\alpha_1, \dots, \alpha_r$ are admissible for $T$.
\item The index of the submodule generated by their vectors is $1$ if $p^n \ne 31$, and it divides $31$ if $p^n = 31$.
\end{enumerate}
Consequently, every prime number in $T$ is settled.
\end{proposition}

\begin{table}[!ht]
\centering
\footnotesize
\setlength{\tabcolsep}{4pt}
\begin{tabular}{crrrrrcl}
\toprule
$p^n$ & $r$ & $|T|$ & $Y$ & $|c| \le$ & $a_i \ne 0$ & $t$ & digits of the values $\operatorname{Nm}(\det C_i)$ \\
\midrule
$31$ & $24\,689$ & $2498$ & $10^6$ & $2$ & $3$ to $8$ & $60$ & $409$, $470$ (gcd $31$) \\
$37$ & $6039$ & $3832$ & $347\,609$ & $2$ & $3$ to $7$ & $120$ & $2916$, $3168$ \\
$41$ & $7800$ & $4434$ & $597\,133$ & $2$ & $3$ to $8$ & $120$ & $3094$, $3591$, $3821$, $3959$ \\
$43$ & $5371$ & $3528$ & $359\,129$ & $2$ & $3$ to $8$ & $120$ & $3858$, $4236$ \\
$47$ & $13\,107$ & $9154$ & $1\,000\,793$ & $2$ & $3$ to $8$ & $126$ & $5444$, $5841$ \\
$53$ & $163\,976$ & $126\,761$ & $10^6$ & $6$ & $8$ to $10$ & $862$ & $43\,113$, $44\,278$ \\
$59$ & $69\,863$ & $58\,566$ & $10^6$ & $6$ & $7$ to $11$ & $823$ & $48\,686$, $50\,453$ \\
$5^3$ & $407\,525$ & $251\,373$ & $31\,620\,443$ & $2$ & $4$ to $7$ & $313$ & $16\,956$, $22\,268$ \\
\bottomrule
\end{tabular}
\caption{The parameters of \cref{prop:joint}. The sixth column shows the number of elements $i \in \mathbb{Z}/p^n\mathbb{Z}$ with $a_i \ne 0$. After $|T| - t$ applications of \cref{lem:pivot}, there remain $t$ elements of $T$, and \cref{lem:det} is applied to matrices of size $t$. For $p^n \in \{31, 53, 59\}$, the least split prime that does not belong to $T$ is $1\,000\,849$, $6\,835\,883$, and $3\,187\,489$, respectively; for the other fields, it is $Y$.}
\label{tab:joint}
\end{table}

\begin{proof}
The last assertion follows from \cref{prop:span}.
The other assertions are verified by a program, as follows.

\begin{enumerate}
\item[(a)] For every element, the program verifies the norm and its factorization into prime numbers.
\item[(b)] For every split prime $q$ in a factorization, the program chooses a ring homomorphism from $\mathbb{Z}[\zeta_{p^{n+1}}]$ to a finite field of characteristic $q$ that sends $\zeta_{p^{n+1}}$ to an element $z$ of order $p^{n+1}$.
It fixes $\mathfrak{q}_q$ once and for all as the intersection of $O_{k_{p^n}}$ and the kernel of this homomorphism.
The images $\rho_i = \sum_{a \in H} z^{g^i a}$ of the Gaussian periods lie in $\mathbb{F}_q$, and for $\alpha = c + \sum_i a_i \eta_i$ we have
\[
\alpha \in \sigma^{-j}(\mathfrak{q}_q) \iff c + \sum_i a_i \rho_{i+j} = 0 \ \text{ in } \mathbb{F}_q .
\]
With this test, the program determines the sets $J_q(\alpha)$ and checks condition (2) of \cref{def:vector}.
\item[(c)] The program then applies \cref{lem:pivot} repeatedly, each time with a unit of the form $\pm x^j$, until $t$ elements of $T$ remain, and it forms square matrices $C_i$ of size $t$ from disjoint sets of the remaining vectors.
For $p^n \in \{31, 37, 41, 43, 47\}$, it computes $\operatorname{Nm}(\det C_i)$ for a few of these matrices; those values that are not zero have the numbers of digits stated in \cref{tab:joint}.
For $p^n \in \{53, 59, 5^3\}$, it computes $\operatorname{Nm}(\det C_i)$ for two of these matrices only, and the table states the numbers of digits of these two values.
The greatest common divisor of the values in the table is $31$ for $p^n = 31$, and it is $1$ in all other cases.
By \cref{lem:det,lem:pivot}, the index of $\mathcal{L}$ divides this greatest common divisor.
\item[(d)] The statement on $Y$ is checked directly on the set $T$. \qedhere
\end{enumerate}
\end{proof}

\begin{remark} \label{rem:det}
The integers $\operatorname{Nm}(\det C_i)$ are computed by the Chinese remainder theorem.
Let $l \equiv 1 \pmod{p^n}$ be a prime number, and let $w \in \mathbb{F}_l$ be an element of order $p^n$.
The maps $x \mapsto w^e$ with $e \in (\mathbb{Z}/p^n\mathbb{Z})^\times$ are the ring homomorphisms $A \to \mathbb{F}_l$, so that $\operatorname{Nm}(\det C_i) \bmod l$ is the product of the determinants of the $\varphi(p^n)$ reductions of $C_i$.
A Hadamard-type bound for $|\operatorname{Nm}(\det C_i)|$ shows how many prime numbers $l$ are needed.
For $p^n = 59$, the bounds have $269\,981$ and $275\,109$ digits, and $28\,943$ and $29\,493$ prime numbers $l < 2^{31}$ were used.
The values $\operatorname{Nm}(\det C_i) \bmod l$ for different $l$ were computed in many separate processes.
A program combines them.
It checks that the value for every required $l$ is present and that the number obtained is less than the bound.
It also computes the values modulo $4$ further prime numbers and checks that they agree with the number obtained.
For $p^n = 5^3$, the program computes the coefficients of $\det C_i \in A$ in the same way and then the norm as a resultant.

The verifier for $p^n \in \{53, 59, 5^3\}$ uses floating-point numbers of double precision in the evaluation of the matrices modulo $l$ described above, and for $p^n = 5^3$ also in the test of the norms modulo prime numbers $l < 2^{31}$.
It uses them only for sums of products of integers, and only when the sum of the absolute values of the terms is less than $2^{53}$.
We assume that the numerical library computes each entry of a product of matrices by adding up the products of the entries, in whatever order; then every partial sum is an integer that is represented exactly.
For $p^n = 59$, the condition is $58 \cdot 2^{47} < 2^{53}$: each sum has at most $58$ terms, and each term is the product of a nonnegative integer below $2^{31}$ and a nonnegative integer below $2^{16}$.
\end{remark}

\begin{remark} \label{rem:data}
The certificates and the verifiers are in the repository \cite{Ueki-class-number-one-repo}; the large files are attached to a release of this repository, as its README describes.
The certificates for $p^n \in \{53, 59, 5^3\}$ have the following SHA-256 checksums.
\begin{center}
\footnotesize
\begin{tabular}{rl}
$53$ & \texttt{83daf04c443412375f9822c04f689ecd30351e389daf142b41827b5f625c6045} \\
$59$ & \texttt{509a5e1efe6295e7125cee956435fdffdeba48218490bbd2bd83f9ca7dfe8c32} \\
$5^3$ & \texttt{7c55f2cd0ce485fb6414e9b582e5d976fd806c4b5a4812224d029a07e4fbc7fb}
\end{tabular}
\end{center}
\end{remark}

\section{Upper bounds for the class number} \label{sec:bound}

This section carries out step 2: \cref{prop:boundmiller} gives the bounds for the four fields $k_{p^n}$ with $p^n \in \{23, 29, 7^2, 3^4\}$, and \cref{prop:boundfriedman} gives the bounds for the other eight fields.

\subsection{Miller's inequality}

Let $\gamma$ denote Euler's constant, and let $\operatorname{rd}(L)$ denote the root discriminant of a number field $L$.
The following is \cite[Lemma 5.1]{Miller2014ActaArith}.

\begin{proposition}[Miller] \label{prop:miller}
Let $L$ be a totally real number field of degree $d$, and let $c$ be a positive real number.
Put $F(x) = e^{-(x/c)^2}/\cosh(x/2)$.
Let $S$ be a set of prime numbers each of which splits completely in $L$ into principal prime ideals.
Put
\[
I(c) = \int_0^\infty \frac{1 - F(x)}{2} \left( \frac{1}{\sinh(x/2)} + \frac{1}{\cosh(x/2)} \right) dx
\]
and
\[
B = \frac{\pi}{2} + \gamma + \log 8\pi - \log \operatorname{rd}(L) - I(c) + 2 \sum_{q \in S} \sum_{k=1}^{\infty} \frac{\log q}{q^{k/2}} F(k \log q) .
\]
If $B > 0$, then $h(L) < 2c\sqrt{\pi}/(dB)$.
\end{proposition}

\begin{proposition} \label{prop:boundmiller}
We have $h(k_{23}) < 30.1354$, $h(k_{29}) < 42.7877$, $h(k_{7^2}) < 152.0639$, and $h(k_{3^4}) < 99.8767$.
\end{proposition}

\begin{proof}
We apply \cref{prop:miller} with the sets of \cref{prop:one} and with the numbers $c$ of \cref{tab:miller}.
Every term of the double sum is positive, so that a partial sum gives a lower bound for $B$.
The partial sum is enclosed by Arb, and $I(c)$ is bounded from above by an enclosure of the integral over a finite interval and explicit bounds for the two remaining parts, near $0$ and near $\infty$; the table shows the result.
\end{proof}

\begin{table}[ht]
\centering
\begin{tabular}{crcccc}
\toprule
$p^n$ & $c$ & $\log \operatorname{rd}(k_{p^n}) \le$ & $I(c) \le$ & $B \ge$ & $h(k_{p^n}) <$ \\
\midrule
$23$ & $60$ & $5.9983367610$ & $1.2660224223$ & $0.3068684$ & $30.1354$ \\
$29$ & $80$ & $6.5023643614$ & $1.2651137825$ & $0.2285484$ & $42.7877$ \\
$7^2$ & $80$ & $5.4803183790$ & $1.2651137825$ & $0.0380603$ & $152.0639$ \\
$3^4$ & $100$ & $4.9369737417$ & $1.2646927462$ & $0.0438183$ & $99.8767$ \\
\bottomrule
\end{tabular}
\caption{The bounds of \cref{prop:boundmiller}. Every entry is rounded in the safe direction, and the last two columns are computed from the values before rounding.}
\label{tab:miller}
\end{table}

\subsection{Friedman's identities}

For a positive integer $d$, an even polynomial $\psi$ in $s - 1/2$ with real coefficients, and a real number $y > 0$, put
\[
g_d^\psi(y) = \frac{1}{2^d} \cdot \frac{1}{2\pi i} \int_{c - i\infty}^{c + i\infty} (\pi^d y)^{-z} (4z - 1) \, \psi(2z) \, \Gamma(z)^d \, dz ,
\]
where $c$ is a positive real number; the integral does not depend on $c$.

\begin{proposition} \label{prop:family}
Let $L$ be a totally real number field of degree $d$ and discriminant $D_L$.
Suppose that $\pm 1$ are the only roots of unity in $L$ and that the different of $L$ is a principal ideal.
Then
\[
\psi(1) \, R(L) = 4 \sum_{\mathfrak{a}} g_d^\psi\bigl( N(\mathfrak{a})^2 / D_L \bigr) ,
\]
where $\mathfrak{a}$ runs over the nonzero principal ideals of $O_L$, and the series converges absolutely.
\end{proposition}

\Cref{prop:family} is the special case $P(s) = (2s - 1)\psi(s)$ of an identity of Friedman \cite[Theorem 2.1 and the remarks after it]{Friedman1989Invent}, for a totally real field whose different is principal.
For $\psi = 1$, it is \cite[Theorem A]{Friedman1989Invent}, in the form used in \cite[Section 3.1]{GranthamSmith2026-arXiv}.
We include a proof in the present notation.

\begin{proof}
Put $\xi(s) = ( \sqrt{D_L} \, \pi^{-d/2} )^s \, \Gamma(s/2)^d \sum_{\mathfrak{a}} N(\mathfrak{a})^{-s}$, where $\mathfrak{a}$ runs over the nonzero principal ideals of $O_L$; this is the completed partial zeta function of the class of principal ideals.
By Hecke's theorem \cite[Chapter VII, Theorem 5.9]{Neukirch}, the function $\xi$ extends to a meromorphic function on $\mathbb{C}$, and its only poles are simple poles at $s = 0$ and $s = 1$.
Moreover, $\xi(s) = \xi_{\mathfrak{d}}(1 - s)$, where $\mathfrak{d}$ denotes the different of $L$; the function $\xi_{\mathfrak{d}}$ is defined in the same way with the ideals in the class of $\mathfrak{d}$.
Since the different is principal, we have $\xi_{\mathfrak{d}} = \xi$.
The residue of $\xi$ at $s = 1$ is $2^{d-1} R(L)$, and the residue at $s = 0$ is $-2^{d-1} R(L)$.

Put $P(s) = (2s - 1)\psi(s)$, so that $P(1 - s) = -P(s)$ and $P(1) = -P(0) = \psi(1)$.
Let $c' > 1$ be a real number, and put $I = \frac{1}{2\pi i} \int_{\operatorname{Re} s = c'} \xi(s) P(s) \, ds$.
We shift the line of integration to $\operatorname{Re} s = 1 - c'$; this is justified since $\Gamma(s/2)^d$ decays exponentially on vertical strips.
The two residues are both equal to $2^{d-1} R(L) \psi(1)$.
On the new line, the substitution $s \mapsto 1 - s$ and the functional equation show that the integral is $-I$.
Hence $I = 2^{d-1} R(L) \psi(1)$.
On the line $\operatorname{Re} s = c'$, we may integrate the Dirichlet series term by term, and with $s = 2z$ the term of $\mathfrak{a}$ is $2^{d+1} g_d^\psi( N(\mathfrak{a})^2 / D_L )$.
\end{proof}

Now let $p^n$ be one of the eight values in \cref{tab:joint}.
By \cref{lem:field}, the assumptions of \cref{prop:family} hold for $L = k_{p^n}$.
Let $\mathcal{P}$ be a finite set of principal prime ideals of $O_{k_{p^n}}$, let $\mathcal{M}$ denote the set of all nonzero ideals of $O_{k_{p^n}}$ whose prime factors all belong to $\mathcal{P}$ (including $O_{k_{p^n}}$ itself), and put
\[
G_{\mathcal{M}}^\psi = \sum_{\mathfrak{a} \in \mathcal{M}} g_{p^n}^\psi\bigl( N(\mathfrak{a})^2/D \bigr) .
\]
For every real number $c > 0$, interchanging the sum and the integral gives
\begin{equation} \label{eq:mellin}
G_{\mathcal{M}}^\psi = \frac{1}{2^{p^n} \pi} \operatorname{Re} \int_0^\infty \Bigl( \frac{\pi^{p^n}}{D} \Bigr)^{-z} (4z - 1)\psi(2z)\Gamma(z)^{p^n} \prod_{\mathfrak{q} \in \mathcal{P}} \bigl( 1 - N(\mathfrak{q})^{-2z} \bigr)^{-1} dt ,
\end{equation}
where $z = c + it$.

\begin{proposition} \label{prop:lower}
Let $Y_0 \ge 1$ be a real number such that every nonzero prime ideal of $O_{k_{p^n}}$ of norm less than $Y_0$ belongs to $\mathcal{P}$.
Let $N_{\mathrm{far}} > Y_0$ and $\sigma_1, \sigma_2 > 1/2$ be real numbers.
Put
\begin{align*}
A_1 &= \sup \bigl\{ \max(0, -g_{p^n}^\psi(y^2/D)) \, y^{2\sigma_1} \bigm| y \in [Y_0, N_{\mathrm{far}}) \bigr\} , \\
A_2 &= \sup \bigl\{ \max(0, -g_{p^n}^\psi(y^2/D)) \, y^{2\sigma_2} \bigm| y \in [N_{\mathrm{far}}, \infty) \bigr\} .
\end{align*}
If $\psi(1) > 0$, then
\[
\psi(1) \, R(k_{p^n}) \ge 4 \bigl( G_{\mathcal{M}}^\psi - A_1 \zeta_{k_{p^n}}(2\sigma_1) - A_2 \zeta_{k_{p^n}}(2\sigma_2) \bigr) ,
\]
where $\zeta_{k_{p^n}}$ denotes the Dedekind zeta function of $k_{p^n}$.
If the right-hand side is positive, then, by \eqref{eq:cnf},
\[
h(k_{p^n}) \le \frac{\psi(1) \, h(k_{p^n})R(k_{p^n})}{4\bigl( G_{\mathcal{M}}^\psi - A_1\zeta_{k_{p^n}}(2\sigma_1) - A_2\zeta_{k_{p^n}}(2\sigma_2) \bigr)} .
\]
\end{proposition}

\begin{proof}
By \cref{prop:family}, the left-hand side is $4$ times the sum of $g_{p^n}^\psi(N(\mathfrak{a})^2/D)$ over the nonzero principal ideals $\mathfrak{a}$.
The ideals in $\mathcal{M}$ are principal, and they contribute $G_{\mathcal{M}}^\psi$.
Let $\mathfrak{a}$ be a principal ideal that does not belong to $\mathcal{M}$.
Then $\mathfrak{a}$ has a prime factor that does not belong to $\mathcal{P}$, so that $N(\mathfrak{a}) \ge Y_0$, and $g_{p^n}^\psi(N(\mathfrak{a})^2/D)$ is at least $-A_1 N(\mathfrak{a})^{-2\sigma_1}$ or at least $-A_2 N(\mathfrak{a})^{-2\sigma_2}$.
Summing over all nonzero ideals gives the assertion.
\end{proof}

\begin{remark} \label{rem:shape}
We do not use any statement about the sign or the monotonicity of the function $g_{p^n}^\psi$.
For $\psi = 1$, Grantham and Smith prove such a statement \cite[Theorem A.1]{GranthamSmith2026-arXiv}: for every integer $d \ge 2$, the function $g_d^1$ has exactly one zero in $(0, \infty)$, it increases strictly up to a single maximum, and it decreases strictly after it.
\end{remark}

\begin{proposition} \label{prop:boundfriedman}
For each $p^n$ in \cref{tab:friedman}, the class number of $k_{p^n}$ is less than the number in the last column.
\end{proposition}

\begin{table}[ht]
\centering
\footnotesize
\setlength{\tabcolsep}{4pt}
\begin{tabular}{ccrccc}
\toprule
$p^n$ & $\psi$ & $Y_0$ & $G_{\mathcal{M}}^\psi \ge$ & negative terms $\le$ & $h(k_{p^n}) <$ \\
\midrule
$31$ & $1$ & $1\,000\,849$ & $3.4715515 \cdot 10^{31}$ & $2.5855 \cdot 10^{28}$ & $444.9206$ \\
$37$ & $1$ & $347\,609$ & $9.8147454 \cdot 10^{39}$ & $2.5624 \cdot 10^{37}$ & $10\,656.72$ \\
$41$ & $1$ & $597\,133$ & $1.4432763 \cdot 10^{46}$ & $6.0749 \cdot 10^{43}$ & $65\,647.61$ \\
$43$ & $1$ & $359\,129$ & $3.3498195 \cdot 10^{50}$ & $6.5812 \cdot 10^{47}$ & $66\,467.43$ \\
$47$ & $1$ & $1\,000\,793$ & $1.6690547 \cdot 10^{57}$ & $1.8346 \cdot 10^{54}$ & $144\,939.68$ \\
$53$ & $\psi_4$ & $1\,000\,003$ & $3.1551672 \cdot 10^{62}$ & $6.9888 \cdot 10^{60}$ & $7.7426 \cdot 10^9$ \\
$59$ & $\psi_4$ & $1\,001\,023$ & $2.3207074 \cdot 10^{73}$ & $1.0733 \cdot 10^{72}$ & $7.6823020 \cdot 10^{10}$ \\
$5^3$ & $\psi_{12}$ & $10\,002\,943$ & $6.1938047 \cdot 10^{114}$ & $4.6306 \cdot 10^{106}$ & $9.5691 \cdot 10^9$ \\
\bottomrule
\end{tabular}
\caption{The bounds of \cref{prop:boundfriedman}. The fifth column is an upper bound for $A_1\zeta_{k_{p^n}}(2\sigma_1) + A_2\zeta_{k_{p^n}}(2\sigma_2)$. Every entry is rounded in the safe direction, and the last column is computed from the values before rounding.}
\label{tab:friedman}
\end{table}

\begin{proof}
We apply \cref{prop:lower}.

\emph{The set $\mathcal{P}$.}
This set consists of $\mathfrak{p}$, of the prime ideals above a set $T'$ of settled split primes, and of prime ideals above prime numbers that are not split primes; all of them are principal by \cref{lem:field,lem:nonsplit,prop:joint}.
For $p^n \in \{31, 37, 41, 43, 47\}$, the set $T'$ is the set $T$ of \cref{prop:joint}.
For $p^n \in \{53, 59\}$, it is the set of the split primes below $10^6$ ($1457$ and $1317$ primes), and for $p^n = 5^3$ it is the set of the $5333$ split primes below $10^7$.
For $p^n \ne 5^3$, we add the ideals $qO_{k_{p^n}}$ for the prime numbers $q < 2000$ with $q \ne p$ that are not split primes.
For $p^n = 5^3$, we add the prime ideals above the prime numbers $q < 10^5$ of residue degree $5$, above the prime numbers $q < 10^4$ of residue degree $25$, and the ideals $qO_{k_{p^n}}$ for the prime numbers $q < 2000$ of residue degree $125$.
The number $Y_0$ is the least split prime that does not belong to $T'$, and every prime ideal of norm less than $Y_0$ belongs to $\mathcal{P}$.

\emph{The polynomials.}
The polynomials $\psi_4$ and $\psi_{12}$ below were chosen by a numerical optimization (\cref{rem:psi}).
The polynomials are $\psi = 1$ for $p^n \in \{31, 37, 41, 43, 47\}$,
\[
\psi_4 = \frac{156\,567}{2\,500\,000} + \frac{398\,679}{100\,000} u^2 - \frac{2373}{2500} u^4 , \qquad u = s - \frac{1}{2} ,
\]
for $p^n \in \{53, 59\}$, and $\psi_{12} = \sum_{k=0}^{6} b_k u^{2k}$ for $p^n = 5^3$, with
\begin{gather*}
b_0 = \tfrac{183\,881\,567}{1\,250\,000} , \quad
b_1 = -\tfrac{1\,195\,938\,079}{500\,000} , \quad
b_2 = \tfrac{853\,604\,753}{50\,000} , \quad
b_3 = -\tfrac{6\,857\,090\,559}{100\,000} , \\
b_4 = \tfrac{102\,518\,291}{625} , \quad
b_5 = -\tfrac{1\,113\,212\,989}{5000} , \quad
b_6 = \tfrac{1\,350\,178\,311}{10\,000} .
\end{gather*}

\emph{The enclosures.}
The product $h(k_{p^n})R(k_{p^n})$ is enclosed by Arb from \eqref{eq:cnf}, and $G_{\mathcal{M}}^\psi$ is enclosed by the rigorous integration of Arb in \eqref{eq:mellin}.
The numbers $\sigma_1$ and $\sigma_2$ lie between $101/200$ and $13/25$; for example, $\sigma_1 = 101/200$ and $\sigma_2 = 51/100$ for $p^n \in \{53, 59\}$.
The numbers $A_1$ and $A_2$ are bounded as described in \cref{rem:neg}, in the same way for all eight fields.
The parameters of each computation are recorded in its output file in the repository.
\end{proof}

\begin{remark} \label{rem:neg}
For a point $y \in [Y_0, N_{\mathrm{far}})$, the value $g_{p^n}^\psi(y^2/D)$ is enclosed by the residue theorem: we shift the line of integration to the left, compute the residues at the poles of $\Gamma(z)^{p^n}$ by power series in Arb, and bound the integral on the new line.
We cover $[Y_0, N_{\mathrm{far}})$ by intervals of width at most $1/64$ in $\log_{10} y$, subdivided where necessary.
No monotonicity is used: on each interval, $g_{p^n}^\psi$ is bounded from below by its Taylor polynomial of degree $1$ at an inner point and a bound for the remainder, which comes from a crude bound for the derivatives.
For $y \ge N_{\mathrm{far}}$, the crude bound for $|g_{p^n}^\psi|$ itself is used.
\end{remark}

\begin{remark} \label{rem:psi}
The polynomials $\psi_4$ and $\psi_{12}$ were chosen by a numerical optimization in floating-point numbers; the proof does not depend on how they were chosen.
For $p^n = 53$, the choice $\psi = 1$ gives no bound with the same set $\mathcal{P}$: in a floating-point computation, the bound for the negative terms is about $2.8$ times $G_{\mathcal{M}}^1$.
The reason is that the main part of the integral \eqref{eq:mellin} comes from points $s = 2z$ near $0.8$, while the identity is normalized at $s = 1$.
For $p^n = 59$, the polynomial $\psi_4$ is the one chosen for $p^n = 53$.
\end{remark}

\section{Excluding prime numbers} \label{sec:ell}

This section carries out step 3 for the eight fields of \cref{tab:friedman}.
\Cref{lem:units} is a criterion involving cyclotomic units, and \cref{prop:ell} records the result of applying it to the prime numbers below the bounds of step 2.

Let $\tau$ denote the restriction to $k_{p^n}$ of the automorphism $\zeta_{p^{n+1}} \mapsto \zeta_{p^{n+1}}^{1+p}$ of $\mathbb{Q}(\zeta_{p^{n+1}})$; it generates $\operatorname{Gal}(k_{p^n}/\mathbb{Q})$.
Put
\[
\eta = \frac{\tau(\pi)}{\pi} = \prod_{a \in H} \frac{1 - \zeta_{p^{n+1}}^{(1+p)a}}{1 - \zeta_{p^{n+1}}^a} .
\]
Since $\tau(\pi)$ and $\pi$ generate the same ideal $\mathfrak{p}$, the element $\eta$ is a unit of $k_{p^n}$.
Let $E$ denote the unit group of $k_{p^n}$, and let $C_{k_{p^n}}$ denote the subgroup of $E$ generated by $-1$ and the conjugates of $\eta$.

\begin{lemma} \label{lem:index}
The index of $C_{k_{p^n}}$ in $E$ is $2^{p^n-1} h(k_{p^n})$.
\end{lemma}

\begin{proof}
By Dedekind's formula for the group determinant, the regulator of $C_{k_{p^n}}$ is
\[
\Bigl| \prod_\chi \sum_\rho \chi(\rho) \log|\rho(\pi)| \Bigr| ,
\]
where $\chi$ runs over the nontrivial characters of $\operatorname{Gal}(k_{p^n}/\mathbb{Q})$ and $\rho$ runs over $\operatorname{Gal}(k_{p^n}/\mathbb{Q})$.
Let $\chi$ be such a character, and let $p^{j+1}$ be its conductor, where $1 \le j \le n$.
Then the factor for $\chi$ is $\sum_{b} \chi(b) \log|1 - \zeta_{p^{j+1}}^b|$, where $b$ runs over $(\mathbb{Z}/p^{j+1}\mathbb{Z})^\times$.
Its absolute value is $p^{(j+1)/2} |L(1, \bar\chi)|$ \cite[Theorem 4.9]{Washington}.
By \cref{lem:field}(1) and \eqref{eq:cnf}, the regulator of $C_{k_{p^n}}$ is therefore $2^{p^n-1} h(k_{p^n}) R(k_{p^n})$.
\end{proof}

\begin{lemma} \label{lem:units}
Let $\ell \ne p$ be an odd prime number.
Let $R$ be a prime number with $R \equiv 1 \pmod{2\ell p^{n+1}}$, let $\mathfrak{r}$ be a prime ideal of $k_{p^n}$ above $R$, and let $\beta \in \mathbb{F}_R^\times$ be an element of order $\ell$.
For $j \in \mathbb{Z}/p^n\mathbb{Z}$, define $d_j \in \mathbb{Z}/\ell\mathbb{Z}$ by
\[
\bigl( \tau^j(\eta) \bmod \mathfrak{r} \bigr)^{(R-1)/\ell} = \beta^{d_j} .
\]
If the polynomials $\sum_{j=0}^{p^n-1} d_j X^j$ and $\Phi_{p^n}(X)$ are coprime in $\mathbb{F}_\ell[X]$, then $\ell$ does not divide $h(k_{p^n})$.
\end{lemma}

\begin{proof}
For the prime numbers $\ell$ with $\ell^{p-1} \equiv 1 \pmod{p^n}$, this is \cite[Lemma 2.2]{Ueki-lindiv} together with $h(k_{p^{n-1}}) = 1$.
The same proof applies to every $\ell$; we include it.
Let $\vartheta \colon E \to \mathbb{Z}/\ell\mathbb{Z}$ denote the homomorphism defined by $(\varepsilon \bmod \mathfrak{r})^{(R-1)/\ell} = \beta^{\vartheta(\varepsilon)}$; it vanishes on $\pm E^\ell$.
We let $X$ act as $\tau$.
Since $\ell \ne p$, the ring $\mathbb{Z}_\ell[X]/(X^{p^n} - 1)$ is a product of discrete valuation rings whose maximal ideals are generated by $\ell$.
The factors of $\mathbb{Z}_\ell[X]/(\Phi_{p^n}(X))$ correspond to the irreducible factors $P_1, P_2, \dots$ of $\Phi_{p^n}$ modulo $\ell$.
By Dirichlet's unit theorem, the module $V = (E/\{\pm 1\}) \otimes \mathbb{Z}_\ell$ is free of rank $1$ over $\mathbb{Z}_\ell[X]/(\sum_{j=0}^{p^n-1} X^j)$.
Suppose that $\ell$ divides $h(k_{p^n})$.
The parts of $V$ and of the image of $C_{k_{p^n}}$ that belong to the factors of $X^{p^{n-1}} - 1$ are the corresponding modules for the field $k_{p^{n-1}}$, since the norm of $\eta$ to $k_{p^{n-1}}$ is the unit of that field defined in the same way.
Moreover, $h(k_{p^{n-1}}) = 1$.
If $n = 1$, then these parts are zero, and only \cref{lem:index} for $k_{p^n}$ is used below.
\Cref{lem:index} and its proof hold for every field $k_{p^j}$ with $j \ge 1$.
Hence, by \cref{lem:index} for $k_{p^n}$ and for $k_{p^{n-1}}$, there is a number $i$ such that the component of $\eta$ for the factor $P_i$ of $\Phi_{p^n}$ is not a generator, so that it lies in $\ell$ times the component of $V$.
Choose integers $a_j$ such that $\sum_{j=0}^{p^n-1} a_j X^j$ reduces to $(X^{p^n} - 1)/P_i$ modulo $\ell$.
Then $\prod_j \tau^j(\eta)^{a_j} \in \pm E^\ell$, so that $\sum_j a_j d_{j+k} = 0$ for every $k \in \mathbb{Z}/p^n\mathbb{Z}$.
This means that $P_i(X)$ divides $\sum_j d_j X^{p^n-j}$ in $\mathbb{F}_\ell[X]/(X^{p^n} - 1)$.
Hence the inverse of a root of $P_i$ is a common root of $\sum_j d_j X^j$ and $\Phi_{p^n}$.
\end{proof}

In the computation, the prime ideal $\mathfrak{r}$ is specified by an element $z \in \mathbb{F}_R$ of order $p^{n+1}$, and then $\tau^j(\eta) \bmod \mathfrak{r} = \prod_{a \in H} (1 - z^{(1+p)^{j+1} a})/(1 - z^{(1+p)^j a})$.
For $\ell \equiv 1 \pmod{p^n}$, the test needs no discrete logarithms.

\begin{lemma} \label{lem:split}
In the situation of \cref{lem:units}, suppose that $\ell \equiv 1 \pmod{p^n}$.
Let $\theta \in \mathbb{F}_\ell$ be an element of order $p^n$, and put $v_j = ( \tau^j(\eta) \bmod \mathfrak{r} )^{(R-1)/\ell} \in \mathbb{F}_R^\times$.
For integers $k$ and $j$, let $t_{kj} \in \{0, \dots, \ell - 1\}$ denote the representative of $\theta^{kj}$.
Then the two polynomials of \cref{lem:units} are coprime if and only if
\[
\prod_{j=0}^{p^n-1} v_j^{\,t_{kj}} \ne 1 \quad \text{for every } k \in \{1, \dots, p^n - 1\} \text{ with } p \nmid k .
\]
\end{lemma}

\begin{proof}
We have $\Phi_{p^n}(X) = \prod_k (X - \theta^k)$ in $\mathbb{F}_\ell[X]$, where $k$ runs over the same set.
Since $v_j = \beta^{d_j}$, the product is $\beta^{\sum_j d_j t_{kj}}$, and it is $1$ if and only if $\sum_j d_j \theta^{kj} = 0$ in $\mathbb{F}_\ell$.
\end{proof}

\begin{proposition} \label{prop:ell}
Let $p^n$ be one of the eight values of \cref{tab:friedman}, let $B_{p^n}$ denote the bound for $h(k_{p^n})$ in that table, let $\ell$ be an odd prime number that does not divide $p^n$, and let $f$ denote the order of $\ell$ modulo $p^n$.
If $\ell^f < B_{p^n}$, then $\ell$ does not divide $h(k_{p^n})$.
\end{proposition}

\begin{table}[ht]
\centering
\footnotesize
\begin{tabular}{crrl}
\toprule
$p^n$ & $\ell \equiv 1 \pmod{p^n}$ & $f \ge 2$ & remarks \\
\midrule
$31$ & $2$ & $1$ & $\ell = 5$ has $f = 3$; largest $\ell$ is $373$ \\
$37$ & $37$ & $1$ & $\ell = 73$ has $f = 2$; largest $\ell$ is $10\,657$ \\
$41$ & $165$ & $2$ & $\ell = 3$ has $f = 8$, $\ell = 163$ has $f = 2$; largest $66\,749$ \\
$43$ & $165$ & $1$ & $\ell = 257$ has $f = 2$; largest $\ell$ is $66\,221$ \\
$47$ & $293$ & $1$ & $\ell = 281$ has $f = 2$; largest $\ell$ is $146\,359$ \\
$53$ & $79\,192\,515$ & $528$ & all $\ell$ with $\ell^f < 10^{11}$; $f \in \{2, 4\}$ \\
$59$ & $58\,012\,365$ & $422$ & all $\ell \equiv 1 \pmod{59}$ below $8.1 \cdot 10^{10}$; $f = 2$ \\
$5^3$ & $4\,549\,954$ & $89$ & all $\ell \equiv 1 \pmod{125}$ below $10^{10}$; $f \in \{2, 4\}$ \\
\bottomrule
\end{tabular}
\caption{The numbers of prime numbers $\ell$ to which \cref{lem:units} was applied. For $p^n \in \{53, 59, 5^3\}$, the remarks give the bounds below which the prime numbers $\ell$ were tested; for the other values of $p^n$, the proof gives them. The third column includes all prime numbers with $f \ge 2$ and $\ell^f < B_{p^n}$, and the remarks give their orders $f$. For $p^n = 53$, the bound is larger than \cref{prop:ell} requires.}
\label{tab:ell}
\end{table}

\begin{proof}
For each $\ell$ counted in \cref{tab:ell}, a program finds a prime number $R \equiv 1 \pmod{2\ell p^{n+1}}$, proves that it is prime, and checks that the two polynomials of \cref{lem:units} are coprime.
For $p^n \in \{53, 59, 5^3\}$ and $\ell \equiv 1 \pmod{p^n}$, it uses \cref{lem:split}; in these cases, the test succeeded with the first prime number $R$ that the program used, except for $p^n = 59$ and $\ell = 4013$, where the second one was needed.
The prime numbers counted in the table include all odd prime numbers $\ell \nmid p^n$ with $\ell^f < B_{p^n}$; for $p^n \in \{31, 37, 41, 43, 47\}$, they are those with $\ell^f$ below $445.158$, $10\,731.548$, $67\,081.618$, $67\,100.600$, and $146\,459.914$, respectively, which are slightly larger than $B_{p^n}$.
For $p^n = 53$, the possible orders are $1$, $2$, $4$, $13$, $26$, and $52$.
If $f \ge 13$ and $\ell^f < B_{p^n}$, then $\ell \in \{3, 5\}$.
Both of these prime numbers have order $52$, and $3^{52} > B_{p^n}$.
Hence no prime number $\ell$ has $f \ge 13$ and $\ell^f < B_{p^n}$.
For $p^n = 59$, the possible orders are $1$, $2$, $29$, and $58$, and the least odd prime number of order $29$ or $58$ is $3$, with $3^{29} > B_{p^n}$.
For $p^n = 5^3$, every odd prime number $\ell \ne 5$ with $\ell^f < B_{p^n}$ has $f \in \{1, 2, 4\}$; this is checked directly, since $f \ge 5$ implies $\ell < 100$.
\end{proof}

\section{Proof of the theorem} \label{sec:proof}

\begin{proof}[Proof of \cref{thm:main}]
We treat $p^n = 23$ together with the degrees in \cref{thm:main}, so that the proof also gives $h(k_{23}) = 1$.
Suppose that a prime number $\ell$ divides $h(k_{p^n})$.
By \cref{cor:rank}, we have $\ell \nmid p^n$ and $\ell^f \le h(k_{p^n})$, where $f$ denotes the order of $\ell$ modulo $p^n$.

Let $p^n \in \{23, 29, 7^2, 3^4\}$, and let $t$ denote the least prime number $\ell' \equiv 1 \pmod{p^n}$; then $t = 47$, $59$, $197$, and $163$, respectively.
By \cref{prop:boundmiller}, we have $\ell^f \le h(k_{p^n}) < t$.
Hence $f \ge 2$ and $\ell^2 < t$.
The prime numbers $\ell \nmid p^n$ with $\ell^2 < t$, and their orders modulo $p^n$, are as follows:
for $p^n = 23$, the prime numbers $2$, $3$, $5$ of order $11$, $11$, $22$;
for $p^n = 29$, the prime numbers $2$, $3$, $5$, $7$ of order $28$, $28$, $14$, $7$;
for $p^n = 7^2$, the prime numbers $2$, $3$, $5$, $11$, $13$ of order $21$, $42$, $42$, $21$, $14$;
for $p^n = 3^4$, the prime numbers $2$, $5$, $7$, $11$ of order $54$, $54$, $27$, $54$.
In every case $\ell^f > t$.
This is a contradiction.

Let $p^n$ be one of the other eight values, and let $B_{p^n}$ be as in \cref{prop:ell}.
By \cref{prop:boundfriedman}, we have $\ell^f < B_{p^n}$, so that $\ell = 2$ by \cref{prop:ell}.
The order of $2$ modulo $p^n$ is $5$, $36$, $20$, $14$, $23$, $52$, $58$, and $100$ for $p^n = 31$, $37$, $41$, $43$, $47$, $53$, $59$, and $5^3$.
If $p^n \notin \{31, 43\}$, then $2^f > B_{p^n}$, which contradicts $\ell^f < B_{p^n}$.
For $p^n \in \{31, 43\}$, the class number $h(k_{p^n})$ is odd, for the following reason.
Ichimura and Nakajima \cite[Proposition 1]{IchimuraNakajima2010AbhHamburg} proved that the $2$-part of the class group of the cyclotomic $\mathbb{Z}_p$-extension of $\mathbb{Q}$ is trivial for every odd prime number $p < 500$.
This class group is the direct limit of the class groups of the fields $k_{p^j}$.
The map from the $2$-part of the class group of $k_p$ to that of $k_{p^j}$ is injective for every $j$, since its composite with the norm map is multiplication by $p^{j-1}$.
Hence the $2$-part of the class group of $k_p$ is trivial.
This is a contradiction.
Hence $h(k_{p^n}) = 1$.
\end{proof}

\textbf{Acknowledgments.}  
The author is grateful to Hyuga Yoshizaki and Georges Gras, who shared their expertise on Weber's class number problem.
The author is also grateful to John Chakkour for helpful communication and for sharing the manuscript \cite{ChakkourKim2026-B23}; at one stage of this work, the method of his repository \cite{Chakkour2026b23} helped the author to move forward.
The author has been partially supported by JSPS KAKENHI Grant Number JP23K12969.

\ 

\textbf{AI Declaration.} 
This work was carried out in November and December 2026 in extensive collaboration with Claude (Anthropic; models Fable 5.2, Opus 5.5, and Opus 5.6, accessed through claude.ai and Claude Code) on the programs, on the computations and their audits, and on the manuscript.
The author takes full responsibility for the content of this note.

{\small
\bibliographystyle{amsalpha}
\bibliography{ju_class_number_one.bbl} %
}

\medskip
{\small\noindent Department of Mathematics, Ochanomizu University,
2-1-1 Otsuka, Bunkyo-ku, Tokyo 112-8610, Japan\\
\textit{E-mail address}: \texttt{uekijun46@gmail.com}\par}

\end{document}